\documentclass{article}
\usepackage{color}
\usepackage{amsfonts}
\usepackage{tikz}
\usepackage{amssymb}
\usepackage{amsmath}
\usepackage{circuitikz}
\usepackage{amsthm}
\usepackage[mathscr]{euscript}
\usepackage{hyperref}
\usepackage{geometry}
\newtheorem{theorem}{Theorem}[section]

\newtheorem{corollary}{Corollary}[section]
\newtheorem{definition}{Definition}[section]
\newtheorem{lemma}{Lemma}[section]
\newtheorem{proposition}{Proposition}[section]
\newtheorem{remark}{Remark}[section]

\newtheorem{assump}{Assumption}[section]
\numberwithin{equation}{section}

\newcommand{\m}{\mathbb}
\newcommand{\ml}{\mathcal}
\newcommand{\p}{\partial}

\makeatletter
\newcommand\RSloop{\@ifnextchar\bgroup\RSloopa\RSloopb}
\makeatother
\newcommand\RSloopa[1]{\bgroup\RSloop#1\relax\egroup\RSloop}
\newcommand\RSloopb[1]%
{\ifx\relax#1%
	\else
	\ifcsname RS:#1\endcsname
	\csname RS:#1\endcsname
	\else
	\GenericError{(RS)}{RS Error: operator #1 undefined}{}{}%
	\fi
	\expandafter\RSloop
	\fi
}
\newcommand\X{0}
\newcommand\RS[1]%
{\begin{tikzpicture}
		[every node/.style=
		{circle,draw,fill,minimum size=1.5pt,inner sep=0pt,outer sep=0pt},
		line cap=round
		]
		\coordinate(\X) at (0,0);
		\RSloop{#1}\relax
	\end{tikzpicture}
}
\makeatother
\newcommand\RSdef[1]{\expandafter\def\csname RS:#1\endcsname}
\newlength\RSu
\RSdef{i}{\draw (\X) -- +(90:\RSu) node{};}
\RSdef{l}{\draw (\X) -- +(135:\RSu) node{};}
\RSdef{r}{\draw (\X) -- +(45:\RSu) node{};}
\RSdef{I}{\draw (\X) -- +(90:\RSu) coordinate(\X I);\edef\X{\X I}}
\RSdef{L}{\draw (\X) -- +(135:\RSu) coordinate(\X L);\edef\X{\X L}}
\RSdef{R}{\draw (\X) -- +(45:\RSu) coordinate(\X R);\edef\X{\X R}}
\RSdef{n}{\draw node{};}
\RSdef{c}{\draw ($\circ$);}
\begin{document}
	\author{Shuolin Zhang, \quad Zhaoyang Yin}
	\title{Fractional Differential Equations Driven by Distributions}
	\date{}

\maketitle
\begin{abstract}
We study nonlinear fractional differential equations with
generalized Caputo derivatives and multiplicative
distributional forcing in a deterministic $\ml C^\alpha$
framework.
For fractional order $\nu\in(0,1]$ and a driving
distribution $\xi\in\mathcal C^{\alpha-\nu}$, where
$0<\alpha<\nu$ and $2\alpha-\nu>0$, we establish global
existence and uniqueness.
The main analytic ingredient is a decomposition of the 
fractional integral, which can combining the fraction integral with Littlewood-Paley theory, and build a regularity estimate in $\ml C^\alpha$. Uniform a priori estimates for regularized equations with continuous dependence then yield global solutions in
$\mathcal C^\alpha_{\mathrm{loc}}([0,\infty))$.
\end{abstract}
\section{Introduction}
Fractional differential equations provide a natural framework
for describing systems with memory
\cite{kilbas2006theory,diethelm2010analysis}.
Their time-fractional operators are nonlocal and account
for the past history of the unknown function.
Among the various definitions, the Caputo derivative is
particularly suited to initial value problems, since it
allows initial conditions to be prescribed in terms of
the usual pointwise values \cite{diethelm2010analysis}.
For $0<\nu<1$ and
$u\in AC_{\mathrm{loc}}([0,\infty))$, it is given by
\[
    \partial_t^\nu u(t)
    =
    \frac{1}{\Gamma(1-\nu)}
    \int_0^t(t-s)^{-\nu}u'(s)\,ds,
\]
where the integral is defined for almost every $t>0$.
When the forcing is irregular, solutions may no longer
be absolutely continuous, motivating a generalized
interpretation of the derivative and the equation.
A distributional framework for generalized Caputo derivatives
was developed by Li and Liu \cite{li2018generalized}.
\par Doan et al. \cite{doan2018asymptotic} studied Caputo fractional
stochastic differential equations driven by Brownian white
noise, with fractional order $\nu\in(1/2,1)$.
Under suitable integrability assumptions and global
Lipschitz conditions on the coefficients, they established
global existence and uniqueness for square-integrable
initial data, together with continuous dependence on the
initial condition in the mean-square sense.
Their approach relies on a Bielecki-type weighted norm for
the associated stochastic Volterra integral equation,
with the stochastic integral interpreted in the Itô sense.
They also obtained an asymptotic separation result for
solutions with distinct initial conditions.

Motivated by this class of equations, we consider fractional
differential equations with more general distributional
forcing:
\begin{equation}\label{eq;Fractional ODE}
    \partial_t^\nu u(t)
    =b(t,u(t))+\sigma(t,u(t))\xi,
    \qquad u(0)=u_0,
\end{equation}
where $\nu\in(1/2,1)$, $\partial_t^\nu$ denotes the generalized
Caputo derivative, and $\xi$ is a distribution of prescribed
regularity.
We study this equation in a deterministic distributional
framework, using Fourier analysis to establish regularity
estimates and local well-posedness.
\par However, these results do not cover equations driven by a general deterministic distribution.  In this paper, we investigate the well-posedness of \eqref{eq;Fractional ODE} with a prescribed initial condition \(u(0)=u_0\in\mathbb R^d\), where \(\xi\in\mathcal C^{\alpha-\nu}\) is a deterministic distribution. As a starting point, we impose the following assumptions, in line with those in the aforementioned work:
\begin{assump}\label{assump}
\begin{itemize}
    \item The fractional order satisfies $\nu\in(1/2,1)$.

    \item The coefficient
    $\sigma:[0,\infty)\times\mathbb R^d\to\mathbb R^d$
    is continuously differentiable in its spatial variable.
    Both $\sigma$ and $D_x\sigma$ are uniformly
    $\alpha$-Hölder continuous in time and globally Lipschitz
    continuous in space: there exists a constant $C_\sigma>0$
    such that
    \[
        \|D_x\sigma(t,x)-D_x\sigma(s,y)\|
        +|\sigma(t,x)-\sigma(s,y)|
        \leq C_\sigma\bigl(|t-s|^\alpha+|x-y|\bigr)
    \]
    for all $s,t\geq0$ and $x,y\in\mathbb R^d$.
    Moreover, $\sigma$ and $D_x\sigma$ are uniformly bounded:
    \[
        \sup_{x\in\mathbb R^d}
        \left(
            \|D_x\sigma(\cdot,x)\|_{L^\infty([0,\infty))}
            +\|\sigma(\cdot,x)\|_{L^\infty([0,\infty))}
        \right)
        \leq C_\sigma.
    \]

    \item The coefficient
    $b:[0,\infty)\times\mathbb R^d\to\mathbb R^d$
    is measurable, uniformly bounded, and globally Lipschitz
    continuous in space, uniformly in time.
    Specifically, there exists a constant $C_b>0$ such that
    \[
        |b(t,x)|\leq C_b,
        \qquad
        |b(t,x)-b(t,y)|\leq C_b|x-y|
    \]
    for all $t\geq0$ and $x,y\in\mathbb R^d$.
\end{itemize}
\end{assump}
Our main result is as follows:
\begin{theorem}\label{th;main result}
     Let $0<\alpha<\nu\leq1$ satisfy $2\alpha-\nu>0$. Let $\xi\in\ml C^{\alpha-\nu}$ and $|u_0|<\infty$. Suppose that Assumption \ref{assump} holds, then equation \eqref{eq;Fractional ODE} admits a unique global solution.
\end{theorem}
\begin{remark}
Our results concern the nonsingular regime and do not
cover the case where $\xi$ is one-dimensional white noise.
Indeed, white noise has regularity
$\xi\in\ml C^{-1/2-}$, while the expected regularity of
the solution is $u\in\ml C^{\nu-1/2-}$.
For a general nonlinear coefficient $\sigma$, the
composition $\sigma(t,u)$ does not improve the regularity
of $u$. Thus, for $\nu\in(0,1]$, the sum of the expected
regularities of $\sigma(t,u)$ and $\xi$ is negative,
and the product $\sigma(t,u)\xi$ cannot in general be
defined by the standard multiplication theory for
H\"older distributions.

Treating this singular regime requires additional
structure, for example through paracontrolled calculus
\cite{gubinelli2015paracontrolled} or suitable rough path
techniques \cite{gubinelli2004controlling,friz2020course}.
For extensions of rough path methods to Volterra equations
with singular kernels, see \cite{harangVolterra}.
Such approaches involve enhanced data encoding the
otherwise ill-defined interactions. In stochastic
settings, the construction of these data may exploit
probabilistic properties and cancellations specific
to the driving noise, which are not available for
a general distribution $\xi$ under our assumptions.
The singular white-noise setting therefore lies
beyond the scope of the present results.
\end{remark}
\subsection{Related work and main contributions}

Several works have developed distributional formulations
of Caputo derivatives and studied fractional differential
equations with irregular forcing.

Li and Liu \cite{li2018generalized} introduced a generalized
definition of Caputo derivatives through a convolution-group
framework. The derivative is defined distributionally,
with an initial-value correction that recovers the classical
Caputo derivative under suitable regularity assumptions.
Their construction applies to a class of integrable functions
$f\in L^1([0,T])$ and relates fractional differential equations
to Volterra integral equations.
They also used Fourier analysis to establish mapping
properties of fractional operators on suitable Sobolev spaces
$\widetilde H^s(0,T)$.
These results provide a relevant foundation for the present
work, since solutions driven by distributions need not
possess the absolute continuity required by the classical
integral representation of the Caputo derivative.
Our analysis focuses on fractional integration of
distributions with negative Hölder--Zygmund regularity $\ml C^\alpha$
and its application to nonlinear equations with
distributional forcing.

In joint work with Lu, Li and Liu \cite{li2017fractional}
studied fractional stochastic differential equations
motivated by the fluctuation-dissipation theorem.
Their model has the representative form
\[
    \partial_t^\nu u(t)=b(u(t))+c\,\dot B_H(t),
\]
where $B_H$ is a fractional Brownian motion and $c$ is a
constant noise amplitude.
They established the existence of strong solutions and
studied their long-time behavior.
This model combines a Caputo derivative with temporally
correlated additive noise.
In \eqref{eq;Fractional ODE}, the forcing takes the
multiplicative form $\sigma(t,u(t))\xi$, where $\xi$ is
a distribution of prescribed regularity.
The dependence of $\sigma$ on the unknown solution requires
estimates for the product $\sigma(\cdot,u)\xi$.
We study this product in a deterministic function-space
framework, without imposing a particular probabilistic law
on the driving distribution.

A closely related analytic approach was developed by
Pr\"omel and Trabs \cite{promel2021paracontrolled} for
Volterra equations with potentially singular convolution
kernels.
A representative equation in their framework is
\[
    u=u_{\mathrm{in}}+\varphi*(\sigma(u)\xi),
\]
where convolution is taken over $\mathbb R$ and
$u_{\mathrm{in}}$ is a prescribed initial term.
Their analysis uses Besov space estimates and, in the
rough regime, paracontrolled distributions with suitable
enhanced driving data.
Their framework includes the Hölder--Zygmund scale and
applications to equations involving fractional derivatives.
In treating finite-time initial value problems, they
localize the driving signal to a finite interval and
reformulate the equations using convolution on the
whole real line.

Our construction incorporates the fixed initial time
directly at the level of Littlewood--Paley blocks.
For each high-frequency block, we use the decomposition
\begin{equation}\label{eq;I;decom;j}
     I_0^\nu(\Delta_j f)(t)
    =
    I_{-\infty}^\nu(\Delta_j f)(t)
    -
    \frac{1}{\Gamma(\nu)}
    (K_t^-,\Delta_j f),
    \qquad j\geq0.
\end{equation}
The first term is estimated using its Fourier multiplier,
while the second is controlled through estimates for
the boundary kernel $K_t^-$.
Together with a separate estimate for the low-frequency
block, these bounds allow us to sum the resulting terms
and establish fractional integration estimates in
Hölder--Zygmund spaces up to the initial time (See Proposition \ref{le;est;regularity}).
The construction avoids multiplying the driving distribution
by a characteristic function.
Combining these estimates with product and composition
estimates, we prove local well-posedness for
\eqref{eq;Fractional ODE} with multiplicative distributional
forcing in the regularity regime considered here.
\subsection{Organization}
The main contribution of this paper is to develop a Fourier-analytic framework for generalized Caputo derivatives and establish the corresponding regularity estimates. As an application, we prove the global well-posedness of \eqref{eq;Fractional ODE}. 
\par The remainder of this paper is organized as follows.
In Section~\ref{sec;basic tools}, we introduce the function
spaces and analytic tools, together with the distributional
formulation of generalized Caputo derivatives.
In Section~\ref{sec;fractional calculus}, we first establish
the decomposition \eqref{eq;I;decom;j} and then use it to
derive regularity estimates.
In Section~\ref{sec;local}, we apply these estimates to prove
local well-posedness.
In Section~\ref{sec;global}, we prove global well-posedness
of the regularized equation and derive uniform a priori
bounds to obtain global solutions to the original equation.

\section{Fractional calculus and analytic tools }\label{sec;basic tools}

\subsection{Caputo derivative and fractional integral}
Firstly, we introduce the Fractional Integral.
\begin{definition}
 The left-sided  Riemann-Liouville Fractional Integral of order $\nu>0$ based at $x=a$, denoted by $I_a^\nu f$, is defined by 
 \begin{equation}
     I_a^\nu f=\frac{1}{\Gamma(\nu)}\int_a^t(t-s)^{\nu-1}f(s)\mathrm ds.
 \end{equation}
 
\end{definition}
For $a=0$, we simply write $I^\nu_0=I^\nu$,  we define $I_{-\infty}^\nu f(t)$ as an improper integral.
\begin{definition}
For $\nu\in(0,1)$, the classical Caputo derivative with initial time $a$ is defined by
\begin{equation}\label{eq;Caputo derivative}
{}^C_a\partial_t^\nu u(t)
=
I_a^{1-\nu}\p_t u,
\end{equation}
for $t\geq a$.
Moreover, when $a=0$, we simply write
\[
{}^C_0\partial_t^\nu=\partial_t^\nu .
\]
\end{definition}
\par Next lemma introduce a useful decomposition when $f$ is sufficient regular.
\begin{lemma}\label{le;decompostion;L1 Linfty}
    Let $\nu\in(0,1)$, $f\in L^1(\mathbb R)\cap L_{}^\infty(\mathbb R)$,
    and $a,t\in\mathbb R$ with $a\leq t$. Then
    $I_a^\nu f\in L^\infty$. Moreover, for $t\geq0$, define
    \[
        K_t^-(r)
        =(t-r)^{\nu-1}\mathbf1_{\{r\leq0\}}
    \]
    Then
    \begin{equation}\label{eq;decomposition;key}
        I^\nu f(t)=I_{-\infty}^\nu f(t)-\frac{(f,K_t^-)}{\Gamma(\nu)}.
    \end{equation}
    where $(f,K_t^-)=\int_{\mathbb R}f(r)K_t^-(r)\,dr$.

    \begin{proof}
        We first consider the case $t-1\leq a\leq t$. In this case,
        \begin{align*}
            \left|\frac{1}{\Gamma(\nu)}
            \int_a^t(t-r)^{\nu-1}f(r)\,dr\right|
            &\lesssim
            \|f\|_{L^\infty}\int_a^t(t-r)^{\nu-1}\,dr
            \lesssim \|f\|_{L^\infty}.
        \end{align*}
        If $a\leq t-1$, splitting the integral at $t-1$ gives
        \begin{equation}\label{eq;decom;I;a}
            I_a^\nu f(t)
            =
            \frac{1}{\Gamma(\nu)}
            \int_a^{t-1}(t-r)^{\nu-1}f(r)\,dr
            +
            \frac{1}{\Gamma(\nu)}
            \int_0^1(1-r)^{\nu-1}f(r+t-1)\,dr.
        \end{equation}
        Since $(t-r)^{\nu-1}\leq1$ for $r\leq t-1$,
        the first term is controlled by $\|f\|_{L^1}$,
        while the second is controlled by $\|f\|_{L^\infty}$.
        Thus, in both cases,
        \[
            \sup_{t\in\m R}|I_a^\nu f(t)|
            \lesssim \|f\|_{L^1}+\|f\|_{L^\infty}<\infty.
        \]
        Applying the same estimates to $|f|$ also establishes
        absolute convergence.

        For each fixed $t\in\mathbb R$, letting $a\to-\infty$
        in \eqref{eq;decom;I;a} and applying the dominated
        convergence theorem yields
        \[
            I_a^\nu f(t)\longrightarrow I_{-\infty}^\nu f(t).
        \]
        Similarly, for $a\leq0\leq t$,
        \[
            \frac{1}{\Gamma(\nu)}
            \int_a^0(t-r)^{\nu-1}f(r)\,dr
            \longrightarrow(f,K_t^-).
        \]
        Finally, for $a\leq0\leq t$, we have
        \[
            I^\nu f(t)
            =
            I_a^\nu f(t)
            -
            \frac{1}{\Gamma(\nu)}
            \int_a^0(t-r)^{\nu-1}f(r)\,dr.
        \]
        Passing to the limit as $a\to-\infty$ proves
        the claimed decomposition.
    \end{proof}
\end{lemma}

\subsection{Distribution theory}
In this section, we introduce fractional derivatives and integrals
in the distributional setting. Let $\ml S(\m R)$ denote the
Schwartz space, and let $\ml D(\m R)=C_c^\infty(\m R)\subset\ml S(\m R)$
denote the space of smooth, compactly supported functions.
Their continuous duals, $\ml S'(\m R)$ and $\ml D'(\m R)$,
are the spaces of tempered distributions and distributions,
respectively. We write
$\langle\cdot,\cdot\rangle_{\ml S'\times\ml S}$ and
$\langle\cdot,\cdot\rangle_{\ml D'\times\ml D}$
for the corresponding duality pairings. We define
\begin{equation}
    \ml D'_+(\m R)
    :=
    \left\{
        f\in\ml D'(\m R):
        \operatorname{supp}f\subset[0,\infty)
    \right\},
\end{equation}
equipped with the topology induced by the strong topology
of $\ml D'(\m R)$.
For $0<\nu<1$ and \(f\in\ml D'_+(\m R)\), the causal Riemann--Liouville derivative is defined by
\begin{equation}\label{eq;def;casual R-L derivative}
   \mathfrak D_t^\nu F
    :=
    \partial_t(g_{1-\nu}*F),
    \qquad
    g_{1-\nu}(t)
    :=
    \frac{t_+^{-\nu}}{\Gamma(1-\nu)}.
\end{equation}
The convolution is well defined because both distributions
are supported in $[0,\infty)$, and $\partial_t$ is understood
in the distributional sense.
\begin{proposition}\label{prop;continuous and equivalent}
For $\nu\in(0,1)$, $\p_t^\nu$ and $\mathfrak D_t^\nu$ has following properties
\begin{itemize}
    \item {$\mathfrak D_t^\nu$ is a continuous linear operator from
$\mathcal D'_+(\mathbb R)$ to itself.}
\item{ Suppose that
$F\in L^1_{\mathrm{loc}}(\mathbb R)$ is supported in
$[0,\infty)$ and its restriction to $[0,\infty)$ belongs
to $AC_{\mathrm{loc}}([0,\infty))$, with right-hand initial
value $F_0=F(0+)$.
Then
\[
    \mathfrak D_t^\nu(F-F_0H)
    =\partial_t^\nu F
    \quad\text{a.e. on }(0,\infty),
\]
where $\partial_t^\nu F$ denotes the classical Caputo
derivative defined in \eqref{eq;Caputo derivative}
and $H=\mathbf1_{[0,\infty)}$.}
\end{itemize}
\begin{proof}
Let $\phi\in\mathcal D(\mathbb R)$ and choose $R>0$
such that $\operatorname{supp}\phi\subset[-R,R]$.
Set
\[
    A_\nu\phi(t)
    :=
    -\frac{1}{\Gamma(1-\nu)}
    \partial_t
    \left(
        \int_t^\infty(r-t)^{-\nu}\phi(r)\,dr
    \right)
    =
    -\frac{1}{\Gamma(1-\nu)}
    \int_0^\infty r^{-\nu}\phi'(t+r)\,dr.
\]
Since $0<\nu<1$, differentiation under the integral sign
gives
\[
    (A_\nu\phi)^{(k)}(t)
    =
    -\frac{1}{\Gamma(1-\nu)}
    \int_0^\infty
        r^{-\nu}\phi^{(k+1)}(t+r)\,dr,
    \qquad k\ge0.
\]
Thus $A_\nu\phi\in C^\infty(\mathbb R)$.
Furthermore, $A_\nu\phi(t)=0$ for $t>R$.

Choose $\psi\in C_c^\infty(\mathbb R)$ such that
$\psi=1$ on $[-1,R+1]$.
Then $\psi A_\nu\phi\in\mathcal D(\mathbb R)$ and
agrees with $A_\nu\phi$ on a neighborhood of
$[0,\infty)$. \eqref{eq;def;generalized Caputo derivative} yields that
\[
    \langle D_t^\nu f,\phi\rangle_{\ml D'\times\ml D}
    =
    \langle f,\psi A_\nu\phi\rangle_{\ml D'\times\ml D}.
\]
In particular, if $f_n\to f$ in $\mathcal D'(\mathbb R)$
and all these distributions are supported in
$[0,\infty)$, then
\[
\begin{aligned}
    \langle D_t^\nu f_n,\phi\rangle_{\ml D'\times\ml D}
    &=
    \langle f_n,\psi A_\nu\phi\rangle_{\ml D'\times\ml D}\\
    &\longrightarrow
    \langle f,\psi A_\nu\phi\rangle_{\ml D'\times\ml D}
    =
    \langle D_t^\nu f,\phi\rangle_{\ml D'\times\ml D}.
\end{aligned}
\]
Hence \(\mathfrak D_t^\nu\) is continuous on $\ml D'_+(\m R)$.

Set $G:=F-F_0H$.
Then $G$ has a representative in
$AC_{\mathrm{loc}}(\mathbb R)$, is supported in
$[0,\infty)$, and satisfies $G(0)=0$.
Moreover, $G'=F'$ almost everywhere on $(0,\infty)$.
For every $T>0$, Tonelli's theorem gives
\[
    \frac{1}{\Gamma(1-\nu)}
    \int_0^T\int_0^t(t-r)^{-\nu}|F'(r)|\,dr\,dt
    =
    \frac{1}{\Gamma(2-\nu)}
    \int_0^T(T-r)^{1-\nu}|F'(r)|\,dr
    <\infty.
\]
Hence the classical Caputo integral is well defined
almost everywhere. In the sense of distributions,
\[
    \mathfrak D_t^\nu G
    =\partial_t(g_{1-\nu}*G)
    =g_{1-\nu}*G'.
\]
Consequently,
\[
    \mathfrak D_t^\nu(F-F_0H)
    =
    \frac{1}{\Gamma(1-\nu)}
    \int_0^t(t-r)^{-\nu}F'(r)\,dr
\]
almost everywhere on $(0,\infty)$.
\end{proof}
\end{proposition}
The preceding proposition shows that $\mathfrak D_t^\nu$
agrees with the classical Caputo derivative for locally
absolutely continuous functions supported in $[0,\infty)$.
For non-zero initial value, we have

This motivates the following extension of the classical
Caputo derivative to locally integrable functions
with a finite right-hand limit at the initial time.

\begin{definition}\label{def;generalized Caputo derivative}
Let $\nu\in(0,1)$ and let
$F\in L^1_{\mathrm{loc}}(\mathbb R)$ satisfy
$\operatorname{supp}F\subset[0,\infty)$.
Assume that $F$ admits a finite right-hand limit
$F(0+)=F_0$.
We define its generalized Caputo derivative by
\begin{equation}\label{eq;def;generalized Caputo derivative}
    \partial_t^\nu F
    :=\mathfrak D_t^\nu(F-F_0H)
    =\partial_t\bigl(g_{1-\nu}*(F-F_0H)\bigr),
    \qquad H=\mathbf1_{[0,\infty)},
\end{equation}
where the derivative and convolution are understood
in the sense of distributions.

If, in addition, the restriction of $F$ to $[0,\infty)$
belongs to $AC_{\mathrm{loc}}([0,\infty))$, then
$\partial_t^\nu F$ agrees with the classical Caputo derivative:
\[
    \partial_t^\nu F(t)
    =
    \frac{1}{\Gamma(1-\nu)}
    \int_0^t(t-s)^{-\nu}F'(s)\,ds
    \quad\text{for a.e. }t>0.
\]
\end{definition}

Throughout the remainder of this paper, $\partial_t^\nu$
denotes the generalized Caputo derivative defined above.

\par Denote by $\ml S'(\m R)$ the space of tempered distributions. Let $\Delta_j$ be the dyadic blocks associated with the Littlewood--Paley decomposition. Then, for any $u\in\ml S'(\m R)$, we have the decomposition
\begin{equation}
    u=\sum_{j\geq -1}\Delta_j u
\end{equation}
in the sense of tempered distributions.
Let $B_{p,r}^s$ denote the Besov space. A distribution $f\in\ml S'(\m R)$ belongs to $B_{p,r}^s$ if
\[
    \|f\|_{B_{p,r}^s}
    :=
    \left(
    \sum_{j\geq -1}
    2^{jsr}\|\Delta_j f\|_{L^p}^r
    \right)^{1/r}
    <\infty ,
\]
with the usual modification when $r=\infty$. We define \(\ml C^s=B_{\infty,\infty}^s \). 

Next lemma is the the characterization of homogeneous Besov spaces $\dot B_{p,r}^\alpha$ with positive indices in terms of finite differences for $\alpha \in (0,1)$.
\begin{lemma}[\cite{bahouri2011fourier}]\label{le;characterization of difference}
    Let $s \in ]0,1[$ and $(p,r) \in [1,\infty]^2$. A constant $C$ exists such that, for any $u \in \mathcal{S}'_h$,
\begin{equation}
C^{-1} \|u\|_{{\dot B}_{p,r}^{s}} \le 
\left\| \frac{\| \tau_{-y} u - u \|_{L^p}}{|y|^s} \right\|_{L^r\left(\mathbb{R}^d; \frac{dy}{|y|^d}\right)} 
\le C \|u\|_{{\dot B}_{p,r}^{s}}.
\end{equation}
\end{lemma}
Hence, for $\alpha\in(0,1)$, the space $\mathcal C^\alpha(\mathbb R)$
coincides with the space of bounded $\alpha$-Hölder continuous
functions, with equivalent norm
\[
    \|f\|_{\mathcal C^\alpha(\mathbb R)}
    :=
    \|f\|_{L^\infty(\mathbb R)}
    +[f]_{\alpha;\mathbb R},
    \qquad
    [f]_{\alpha;\mathbb R}
    :=
    \sup_{s<t}
    \frac{|f(t)-f(s)|}{|t-s|^\alpha}.
\]
We use this equivalent norm in what follows.

Similarly, for a compact interval $[a,b]$, define
\[
    \mathcal C^\alpha([a,b])
    :=
    \left\{
        f\in C([a,b]):
        \|f\|_{\mathcal C^\alpha([a,b])}<\infty
    \right\},
\]
where
\[
    \|f\|_{\mathcal C^\alpha([a,b])}
    :=
    \sup_{t\in[a,b]}|f(t)|
    +\sup_{a\leq s<t\leq b}
    \frac{|f(t)-f(s)|}{|t-s|^\alpha}.
\]

To apply whole-line estimates to functions defined on
a finite interval, we use constant extensions.
For $0\leq a<b$ and $u\in\mathcal C^\alpha([a,b])$, set
\begin{equation}\label{eq;constant;extension}
      E_{a,b}u(r):=
    \begin{cases}
        u(a), & r<a,\\
        u(r), & a\leq r\leq b,\\
        u(b), & r>b.
    \end{cases}
\end{equation}
Consequently,
\begin{equation}\label{eq;est;constant extension}
    \|E_{a,b}u\|_{\mathcal C^\alpha(\mathbb R)}
    \leq
    \|u\|_{\mathcal C^\alpha([a,b])}.
\end{equation}
\par The Bony paraproduct decomposition is a fundamental tool for defining products between distribution with insufficient regularity. For $f,g\in \ml S$,  let $  S_j u=\sum_{k\leq j-1}\Delta_ku$, we defined the paraproduct
\begin{align*}
f\prec g:=\sum_{j}S_{j-1}f\Delta_jg\quad f\succ g:=g\prec f\quad f\circ g:=\sum_{\vert k-j\vert\leq 1}\Delta_k f\Delta_j g
\end{align*}
Formally, we have the Bony decomposition
\begin{align*}
    f\cdot g=f\prec g+f\succ g+f\circ g
\end{align*}
The above series are well-defined in $\ml S'(\m R)$ under suitable regularity assumptions, which will be specified in the following lemma.
\begin{lemma}[\cite{bahouri2011fourier}]\label{le;est;paraproduct}
		Define $f\prec g:=\sum_{j}S_{j-1}f\Delta_jg$, $f\succ g:=g\prec f$, $f\circ g:=\sum_{\vert k-j\vert\leq 1}\Delta_k f\Delta_j g$, let $p,r\in[1,\infty]$ and $s\in\m R$, then we have the following estimates
		\begin{itemize}
			\item{1. If $k\in \mathbb{N}$, then
				$$\Vert f\prec g\Vert_{B^s_{p,r}}\leq C\Vert f\Vert_{L^\infty}\Vert D^k g\Vert_{B_{p,r}^{s-k}}.$$}
			\item{2. If $k\in \mathbb{N}$, $t<0$ and $\frac{1}{r}=\min(1,\frac{1}{r_1}+\frac{1}{r_2})$, then $$\Vert f\prec g\Vert_{B_{p,r}^{s+t}}\leq C\Vert f\Vert_{B_{\infty,r_1}^t}\Vert D^k g\Vert_{B_{p,r_2}^{s-k}}.$$}
			\item{3. If $\frac{1}{p}=\frac{1}{p_1}+\frac{1}{p_2}\leq1$, $\frac{1}{r}=\frac{1}{r_1}+\frac{1}{r_2}\leq1$ and $s=s_1+s_2>0$, then
				$$\Vert f\circ g\Vert_{B_{p,r}^{s}}\leq C\Vert f\Vert_{B_{p_1,r_1}^{s_1}}\Vert g\Vert_{B_{p_2,r_2}^{s_2}}.$$}
		\end{itemize}
	The above estimate also holds if we replace \(\dot\Delta_j\) with \(\Delta_j\) and \(\dot S_j\) with \(S_j\).
    \end{lemma}
    As a corollary, we have
    \begin{corollary}\label{coro;est;product;Holder}
        Let $f\in \ml C^\alpha$ and $g\in \ml C^\beta$, if $\alpha+\beta>1$, we have $f\cdot g$ can be well-defined and
        \begin{equation}
            \Vert fg\Vert_{\min(\alpha,\beta)}\lesssim \Vert f\Vert_\alpha\Vert g\Vert_\beta
        \end{equation}
        Moreover, let $\phi\in C_b^1$, and $\beta\in(-1,0)$, we have
        \begin{equation}
            \Vert \phi g\Vert_{\beta}\lesssim \Vert \phi\Vert_{C_b^1}\Vert g\Vert_\beta
        \end{equation}
    \end{corollary}
   Let $F$ be a bounded smooth function. When $u$ has positive Hölder regularity, the nonlinear composition $F(u)$ admits a paralinearization in terms of Bony's paraproduct. More precisely, we have the following result.

\section{Fractional calculus}\label{sec;fractional calculus}
In this section, we introduce some useful properties for regularity of integral operator $I^\nu$
We firstly introduce some properties for fractional calculus
\begin{lemma}\label{le;R-L integral}
    Let $\alpha, \beta>0$, $f\in L^1([0,T])$, then for any $t\in[0,T]$, we have $I^\alpha I^\beta f(t)=I^\beta I^\alpha f(t)=I^{\alpha+\beta} f(t)$
\begin{proof}
    By a directly calculation, we have
    \begin{align*}
        I^{\alpha}(I^\beta f)(t)=&\frac{1}{\Gamma(\alpha)\Gamma(\beta)} \int_0^t (t-s)^{\alpha-1}\int_0^s(s-r)^{\beta-1}f(r)\mathrm dr\mathrm ds\\
        =&\frac{1}{\Gamma(\alpha)\Gamma(\beta)}\int_0^t f(r)\int_{r}^t (t-s)^{\alpha-1}(s-r)^{\beta-1}\mathrm ds\mathrm dr
    \end{align*}
   It follows from the variable changing  $\bar s=\frac{s-r}{t-r}$ that
   \begin{align*}
       \int_r^t (t-s)^{\alpha-1}(s-r)^{\beta-1}\mathrm ds=(t-r)^{\alpha+\beta-1}\int_0^1(1-\bar s)^{\alpha-1}\bar s^{\beta-1}\mathrm d\bar s=(t-r)^{\alpha+\beta-1}B(\alpha,\beta)
   \end{align*}
   and the result is follows from the inequality $\frac{B(\alpha,\beta)}{\Gamma(\alpha)\Gamma(\beta)}=\frac{1}{\Gamma(\alpha+\beta)}$.
   
\end{proof}
\end{lemma}
\begin{proposition}\label{prop;fde}
Let $0<\nu<1$, $f\in L^1(0,T)$,
and $u\in AC([0,T])$.
If $u$ satisfies
\begin{equation}\label{eq;linear fractional equation}
    \partial_t^\nu u=f(t)
    \quad\text{a.e.\ on }(0,T),
    \qquad u(0)=u_0\in\mathbb R^n,
\end{equation}
then $u$ satisfies the integral equation
\begin{equation}\label{eq;representation}
    u(t)=u_0+\frac{1}{\Gamma(\nu)}
    \int_0^t(t-s)^{\nu-1}f(s)\,\mathrm ds
    \quad\text{for a.e.\ }t\in(0,T).
\end{equation}
Conversely, if $u\in AC([0,T])$
satisfies \eqref{eq;representation} and $u(0)=u_0$,
then $u$ satisfies \eqref{eq;linear fractional equation}.

\begin{proof}
By Proposition \ref{prop;continuous and equivalent} and Definition \ref{def;generalized Caputo derivative},
\begin{equation}\label{eq;Caputo derivative;a=0}
    \partial_t^\nu u=I^{1-\nu}\partial_t u.
\end{equation}
Since $u\in AC([0,T])$,
we have $\partial_t u\in L^1(0,T)$.
By Lemma \ref{le;R-L integral},
\[
    I^\nu\partial_t^\nu u
    =I^\nu I^{1-\nu}(\partial_t u)
    =\int_0^t\partial_su(s)\,\mathrm ds
    =u(t)-u(0).
\]
This proves \eqref{eq;representation}.

Conversely, suppose that $u$ satisfies
\eqref{eq;representation} and $u(0)=u_0$.
The preceding identity gives
\[
    I^\nu(\partial_t^\nu u-f)=0.
\]
Applying $I^{1-\nu}$ and using
Lemma \ref{le;R-L integral}, we obtain
\[
    I^1(\partial_t^\nu u-f)=0.
\]
Differentiating this identity yields
$\partial_t^\nu u=f$ almost everywhere on $(0,T)$,
which completes the proof.
\end{proof}
\end{proposition}
In Lemma \ref{le;decompostion;L1 Linfty}, we establish the
decomposition \eqref{eq;decomposition;key} for $f\in L^1\cap L^\infty$. We next extend this decomposition to bounded functions whose Fourier transforms are supported in a dyadic annulus.
\begin{lemma}
  Let $\nu\in(0,1)$, $f\in L^\infty$, and $a,t\in\mathbb R$
    with $a\leq t$. If
    $\operatorname{supp}\widehat f\subset 2^{j}\mathcal C$,
    then $I_a^\nu f\in L^\infty$.
    Moreover, for $t\geq0$, the decomposition
    \eqref{eq;decomposition;key} also holds.
    \begin{proof}
      Since $\widehat f$ is supported away $0$, we define $F=D^{-1}f$. By Lemma 2.2 in \cite{bahouri2011fourier}, we have
        \[
            \|F\|_{L^\infty}
            \lesssim 2^{-j}\|f\|_{L^\infty}.
        \]
        For $a\geq t-1$, the integral is absolutely convergent
        because $f\in L^\infty$ and $\nu>0$. For $a\leq t-1$, integration by parts gives
        \begin{equation}\label{eq;integral by parts}
            \begin{aligned}
            \int_a^{t-1}(t-r)^{\nu-1}f(r)\,dr
            =&F(t-1)-(t-a)^{\nu-1}F(a)\\
            &-(1-\nu)\int_a^{t-1}(t-r)^{\nu-2}F(r)\,dr.
        \end{aligned}
        \end{equation}
        Since $F\in L^\infty$ and $0<\nu<1$, the boundary
        term at $a$ tends to zero as $a\to-\infty$,
        while the last integral converges absolutely.
        Thus $I_{-\infty}^\nu f(t)$ is well defined and satisfy
        \begin{equation}\label{eq;decom;I;-infty}
        \begin{aligned}
              I_{-\infty}^\nu f(t)=&F(t-1)+\frac{1}{\Gamma(\nu)}\int_{0}^1(1-r)^{\nu-1}f(r+t-1)\mathrm dr\\
              &-(1-\nu)\int_{-\infty}^{t-1}(t-r)^{\nu-2}F(r)\mathrm dr
        \end{aligned}
        \end{equation}
        Splitting the integral at $r=0$ yields
        \eqref{eq;decomposition;key}, as in
        Lemma~\ref{le;decompostion;L1 Linfty}, then we finish our proof.
    \end{proof}
\end{lemma}
\begin{lemma}\label{le;I;infty}
Let $\nu\in(0,1)$ and let $f\in L^\infty(\mathbb R)$ satisfy
$\operatorname{supp}\widehat f\subset 2^{j}\mathcal C$ for $j\in\m Z$
Then
\[
    \mathcal F(I_{-\infty}^\nu f)(\tau)
    =(i\tau)^{-\nu}\widehat f(\tau).
\]
Moreover, $I_{-\infty}^\nu f\in C^\infty$ and 
\begin{align*}
    \Vert I_{-\infty}^\nu f\Vert_{L^\infty}\lesssim 2^{-j\nu}\Vert f\Vert_{L^\infty}.
    \end{align*}
\begin{proof}
\par
To establish the Fourier multiplier identity, we first
approximate $f$ by Schwartz functions.
Let $\eta\in C_c^\infty$ satisfy $0\leq\eta\leq1$ and have
support near $0$. Choose
$\psi\in C_c^\infty(\mathbb R\setminus\{0\})$ such that
$\psi=1$ near $2^{j}\mathcal C$ and $\rho=\ml F^{-1}\psi$ and define
$f_\varepsilon:=\rho*(\eta(\varepsilon\cdot)f)$.
Then
\begin{equation}\label{eq;properties;f;app}
    f_\varepsilon\in\mathcal S\subset L^1,\qquad
    f_\epsilon\to f
    \quad\text{in }C_{\mathrm{loc}}^\infty,\qquad
    \operatorname{supp}\widehat f_\varepsilon
    \subset\operatorname{supp}\psi,\qquad
    \sup_{\epsilon>0}\|f_\epsilon\|_{L^\infty}<\infty.
\end{equation}
Applying Theorem 2.8 in \cite{jin2021fractional} to
$f_\varepsilon$, we obtain
\begin{equation}\label{eq;Fourier multiplier;app}
    \mathcal F I_{-\infty}^\nu f_\varepsilon(\tau)
    =(i\tau)^{-\nu}\widehat f_\varepsilon(\tau).
\end{equation}
We now pass to the limit on both sides.
For the right-hand side, \eqref{eq;properties;f;app} gives,
for every $\phi\in\mathcal S$,
\begin{align*}
    \langle(i\tau)^{-\nu}\widehat f_\varepsilon(\tau),
    \phi(\tau)\rangle_{\mathcal S'\times\mathcal S}
    &=
    \langle\widehat f_\varepsilon(\tau),
    (i\tau)^{-\nu}\widetilde \psi\phi(\tau)
    \rangle_{\mathcal S'\times\mathcal S}\\
    &\longrightarrow
    \langle(i\tau)^{-\nu}\widehat f(\tau),
    \phi(\tau)\rangle_{\mathcal S'\times\mathcal S},
\end{align*}
where $\widetilde\psi\in C_c^\infty(\mathbb R\setminus\{0\})$
equals $1$ on a neighborhood of $\operatorname{supp}\psi$.
Here we use $(i\tau)^{-\nu}\widetilde\psi\phi\in\mathcal S$. Hence $(i\tau)^{-\nu}\widehat f_\varepsilon\to (i\tau)^{-\nu}\widehat f$ in $\ml S'$.

\par
For the left-hand side of \eqref{eq;Fourier multiplier;app}, we show that
$I_{-\infty}^\nu f_\varepsilon\to I_{-\infty}^\nu f$
in $\mathcal S'$.
Fix $t\in\mathbb R$. By \eqref{eq;properties;f;app},
\[
    \left|
    \frac{1}{\Gamma(\nu)}
    \int_0^1(1-r)^{\nu-1}
    (f_\epsilon-f)(r+t-1)\,dr
    \right|\longrightarrow0
    \qquad\text{as }\varepsilon\to0.
\]
To handle the remaining part of the integral, let
$F_\varepsilon=D^{-1}f_\varepsilon$, using \eqref{eq;properties;f;app}, we obtain that for every $a\in\mathbb R$,
\[
    \left|
    \int_a^{t-1}(t-r)^{\nu-2}
    (F_\varepsilon-F)(r)\,dr
    \right|\longrightarrow0
    \qquad\text{as }\varepsilon\to0.
\]
Noting that $\sup_{\varepsilon>0}\|F_\varepsilon\|_{L^\infty}
    +\|F\|_{L^\infty}<\infty$.
Then we have
\[
\begin{aligned}
    \left|\int_{-\infty}^a
    (t-r)^{\nu-2}(F_\varepsilon-F)(r)\,dr
    \right|\lesssim
    (t-a)^{\nu-1}\|F_\varepsilon-F\|_{L^\infty}\to0\qquad\text{as }a\to0.
\end{aligned}
\]
uniformly in $\varepsilon$.
Combining these observations with the decomposition
\eqref{eq;decom;I;-infty}, we conclude that
\begin{equation}\label{eq;I;-infty;convergence}
    I_{-\infty}^\nu f_\varepsilon(t)
    \longrightarrow I_{-\infty}^\nu f(t)
    \qquad\text{for every }t\in\mathbb R.
\end{equation}
Together with
$\sup_{\epsilon>0}\|f_\epsilon\|_{L^\infty}<\infty$,
the Lebesgue dominated convergence theorem yields the
claimed convergence in $\mathcal S'$.
Since the Fourier transform is a topological isomorphism
of $\mathcal S'(\mathbb R)$ onto itself, passing to the limit
in \eqref{eq;Fourier multiplier;app} gives
\[
    \mathcal F(I_{-\infty}^\nu f)(\tau)
    =(i\tau)^{-\nu}\widehat f(\tau),\quad in \quad \ml S'.
\]

Finally, the Fourier multiplier identity allows us to write
\[
    I_{-\infty}^\nu f
    =\mathcal F^{-1}\bigl(\psi(i\cdot)^{-\nu}\bigr)*f.
\]
Since $\psi(i\cdot)^{-\nu}\in\mathcal S$, its inverse
Fourier transform also belongs to $\mathcal S$.
It follows that $I_{-\infty}^\nu f\in C^\infty$. Moreover, it follows by Lemma 2.2 in \cite{bahouri2011fourier} that
\begin{align*}
    \Vert I_{-\infty}^\nu f\Vert_{L^\infty}\lesssim 2^{-j\nu}\Vert f\Vert_{L^\infty},
    \end{align*}
    then we finish our proof.
\end{proof}
\end{lemma}

\begin{lemma}\label{le;K}
Let $0<\nu<1$ and define $K_t^-(r)=(t-r)^{\nu-1}\mathbf 1_{\{r\leq0\}}$. Then, $K_t^-(\cdot)\in \dot B_{1,\infty}^\nu(\m R)$ and for $j\in \m Z$, we have $\Vert \dot\Delta_j K_t^-\Vert_{L^1}\lesssim 2^{-j\nu}$. Moreover, let $f\in L^\infty$ satisfy $\operatorname{supp}\widehat f\subset{2^{j}\ml C}$ for $j\geq0$, then
\begin{equation*}
   \sup_{t\geq0} | (K_t^-,f)|\lesssim 2^{-j\nu}\Vert f\Vert_{L^\infty}.
\end{equation*}
\end{lemma}
\begin{proof}
We first prove that $K_t^-$ belongs to the homogeneous Besov space $\dot B^\nu_{1,\infty}(\mathbb R)$. Indeed, by Lemma \ref{le;characterization of difference}, it is enough to show that
\begin{equation}\label{eq;difference;K}
    \|K_t^-(\cdot-z)-K_t^-\|_{L^1}
\lesssim |z|^\nu .
\end{equation}
We consider separately the cases $z\geq0$ and $z<0$. Assume first that $z\geq0$. Then
\[
\begin{aligned}
\|K_t^-(\cdot-z)-K_t^-\|_{L^1}
=&\int_{\mathbb R}|K_t^-(r-z)-K_t^-(r)|\,dr\\
=&\int_{-\infty}^{0}|K_t^-(r-z)-K_t^-(r)|\,dr
+\int_0^z |K_t^-(r-z)|\,dr\\
=:&I_1+I_2 .
\end{aligned}
\]

For the second term, we have
\[
\begin{aligned}
I_2=\int_0^z(t-r+z)^{\nu-1}dr=\frac{(t+z)^\nu-t^\nu}{\nu}
\lesssim z^\nu.
\end{aligned}
\]
 For the first term, after the change of variables $x=t-r$, we obtain
\[
\begin{aligned}
I_1
&=\int_t^\infty
\big(x^{\nu-1}-(x+z)^{\nu-1}\big)\,dx .
\end{aligned}
\]
Since $0<\nu<1$, we can write
\[
x^{\nu-1}-(x+z)^{\nu-1}
=(1-\nu)\int_0^z(x+y)^{\nu-2}\,dy .
\]
Therefore, by Fubini's theorem,
\[
\begin{aligned}
I_1
&=(1-\nu)
\int_0^z\int_t^\infty(x+y)^{\nu-2}\,dx\,dy\\
&=\int_0^z(t+y)^{\nu-1}\,dy\lesssim z^\nu .
\end{aligned}
\]

Now suppose that $z<0$. Let $h=-z>0$. Then
\[
\begin{aligned}
\|K_t^-(\cdot-z)-K_t^-\|_{L^1}
=&\int_{\mathbb R}|K_t^-(r+h)-K_t^-(r)|\,dr\\
=&\int_{-\infty}^{-h}
|(t-r-h)^{\nu-1}-(t-r)^{\nu-1}|\,dr\\
&+\int_{-h}^{0}(t-r)^{\nu-1}dr\\
=:&J_1+J_2 .
\end{aligned}
\]

The second term satisfies
\[
J_2
=\int_t^{t+h}x^{\nu-1}dx
=\frac{(t+h)^\nu-t^\nu}{\nu}
\lesssim h^\nu .
\]

For the first term, using $x=t-r-h$, we obtain
\[
\begin{aligned}
J_1
&=\int_t^\infty
\big(x^{\nu-1}-(x+h)^{\nu-1}\big)\,dx\\
&=(1-\nu)\int_0^h\int_t^\infty(x+y)^{\nu-2}\,dx\,dy\\
&=\int_0^h(t+y)^{\nu-1}dy\lesssim h^\nu .
\end{aligned}
\]

Combining the two cases yields \eqref{eq;difference;K}.
Hence $K_t^-\in\dot B^\nu_{1,\infty}(\mathbb R)$
for every $t\geq0$. By Lemma~\ref{le;characterization of difference},
\[
    \|\dot\Delta_i K_t^-\|_{L^1}
    \lesssim 2^{-i\nu},
\]
uniformly in $t\geq0$.

Fix $t\geq0$, and $f\in L^\infty(\mathbb R)$ satisfy
$\operatorname{supp}\widehat f\subset2^j\mathcal C$. Using \eqref{eq;properties;f;app}, we have
\[
    (K_t^-,f_\varepsilon)
    :=\sum_{|i-j|\leq1}(\dot\Delta_i K_t^-,f_\varepsilon).
\]
Since $\dot\Delta_i K_t^-\in L^1$, by \eqref{eq;properties;f;app}, we have $(\dot\Delta_i K_t^-,f_\varepsilon)\to (\dot\Delta_i K_t^-,f)$ for every $t\in\m R$. Similar as the proof of \eqref{eq;I;-infty;convergence}, we have
\begin{equation}
    (K_t^-,f_\varepsilon)\to(K_t^-,f),\qquad \text{for every }t\in\m R.
\end{equation}
Hence we have 
\[
    (K_t^-,f)
    :=\sum_{|i-j|\leq1}(\dot\Delta_i K_t^-,f).
\]
Using H\"older inequality, we obtain
\[
\begin{aligned}
    |(K_t^-,f)|
    &\leq
    \sum_{|i-j|\leq1}
    \|\dot\Delta_i K_t^-\|_{L^1}\|f\|_{L^\infty}\\
    &\lesssim 2^{-j\nu}\|f\|_{L^\infty},
\end{aligned}
\]
uniformly in $t\geq0$, which finish our proof.
\end{proof}
\begin{lemma}\label{le;est;regularity}
    Let $0<\alpha<\nu\leq1$ and $u\in\mathcal C^{\alpha-\nu}(\mathbb R)$. Then there exists a unique $U\in\mathcal C_{\mathrm{loc}}^{\alpha}(\mathbb R)$ vanishing on $(-\infty,0)$ such that for any $t\geq0$
    \[
        \partial_t^\nu U= u,\qquad U(0)=0. 
    \]
   Here $\p_t^\nu$ is generalized Caputo derivative as defined in Definition \ref{def;generalized Caputo derivative}. We write $U=I^\nu u$. Moreover, for all $t,s\in\mathbb R$ with
    $|t-s|\leq1$,
    \begin{equation}\label{eq:holder-I-nu}
        |U(t)-U(s)|
        \lesssim
        \|u\|_{\alpha-1}|t-s|^{\alpha}.
    \end{equation}
    and if $u$ is supported on $[-T,T]$, then 
    \[
        \|U\|_{\alpha}
        \lesssim_T
        \|u\|_{\alpha-\nu}.
    \]

    \begin{proof}
   We only consider the case of $\nu\in(0,1)$, for the case of $\nu=1$, the proof is similar.  For $j\geq-1$, define
        \[
            U_j(t)
            :=
            \frac{1}{\Gamma(\nu)}
            \int_0^t (t-r)^{\nu-1}\Delta_j u(r)\,dr,
            \qquad t\geq0,
        \]
        and set $U_j(t)=0$ for $t<0$. Since $ \Delta_j u\in L_{\mathrm {loc}}^1$, then $U_j(t)\in AC_{\mathrm {loc}}$. It then follows from Proposition~\ref{prop;fde} that
        \[
            \partial_t^\nu U_j=\Delta_ju.
        \]
     For $j\ge0$, we have
$\operatorname{supp}\widehat{\Delta_j u}\subset 2^j\mathcal C$.
By Lemma~\ref{le;I;infty} and~\ref{le;K}, for every $t\ge0$,
\begin{equation}\label{eq;I;decom;localization}
        I^\nu(\Delta_j u)(t)
    =
    I_{-\infty}^\nu(\Delta_j u)(t)
    -
    \frac{1}{\Gamma(\nu)}
    (\Delta_j u,K_t^-),
\end{equation}
with
\[
    \|I_{-\infty}^\nu(\Delta_j u)\|_{L^\infty(\mathbb R)}
    \lesssim
    2^{-j\nu}\|\Delta_j u\|_{L^\infty},
\]
and
\[
\begin{aligned}
    \sup_{t\ge0}|(\Delta_j u,K_t^-)|
    &\lesssim
    2^{-j\nu}\|\Delta_j u\|_{L^\infty}.
\end{aligned}
\]
Consequently, since $U_j(t)=0$ for $t\leq0$ and $U_j(t)=I^\nu (\Delta_j u)(t)$ for $t\geq0$, combining above estimates with \eqref{eq;I;decom;localization}, we have
\begin{equation}\label{eq;est;U;j geq0}
     \|U_j\|_{L^\infty(\mathbb R)}
    \lesssim
    2^{-j\alpha}\|u\|_{\alpha-\nu}.
\end{equation}
Since $\alpha>0$, \eqref{eq;est;U;j geq0} implies that $\sum_{j\ge0}U_j$ converges uniformly on $\mathbb R$. Thus, including the low-frequency term $U_{-1}$, the series
\[
    U:=\sum_{j\ge-1}U_j
\]
converges locally uniformly, and hence in
$\mathcal D'(\mathbb R)$.
Since all partial sums are supported in $[0,\infty)$ and $U(0)=0$, Proposition \ref{prop;continuous and equivalent} yields
\[
    \partial_t^\nu U
    =\lim_{n\to\infty}\partial_t^\nu
      \left(\sum_{j=-1}^nU_j\right)
    =\lim_{n\to\infty}\sum_{j=-1}^n\Delta_j u
    =u
    \quad\text{in }\mathcal D'_+(\m R).
\]
Next, we obtain the regularity of $U$.
      Let $0\leq s<t$ and put
        $h=t-s\leq1$. We have
        \begin{align*}
            U_j(t)-U_j(s)
            =
            \frac1{\Gamma(\nu)}
            \bigg[
                &\int_s^t (t-r)^{\nu-1}\Delta_j u(r)\,dr\\
                &+
                \int_0^s
                \big((t-r)^{\nu-1}-(s-r)^{\nu-1}\big)
                \Delta_j u(r)\,dr
            \bigg].
        \end{align*}
        For the first term,
        \[
            \left|
                \int_s^t (t-r)^{\nu-1}\Delta_j u(r)\,dr
            \right|
            \lesssim
            h^\nu\|\Delta_j u\|_{L^\infty}.
        \]
        Moreover, since $0<\nu<1$,
        \begin{align*}
            &\left|
                \int_0^s
                \big((t-r)^{\nu-1}-(s-r)^{\nu-1}\big)
                \Delta_j u(r)\,dr
            \right|\\
            &\qquad\leq
            \|\Delta_j u\|_{L^\infty}
            \left|
                \int_0^s
                \big((t-r)^{\nu-1}-(s-r)^{\nu-1}\big)\,dr
            \right|\\
            &\qquad\lesssim
            \|\Delta_j u\|_{L^\infty}
            \big(|t^\nu-s^\nu|+|t-s|^\nu\big)
            \lesssim
            h^\nu\|\Delta_j u\|_{L^\infty}.
        \end{align*}
        Consequently,
        \begin{equation}\label{eq:low-frequency-Uj}
            |U_j(t)-U_j(s)|
            \lesssim
            h^\nu\|\Delta_j u\|_{L^\infty}
            \lesssim
            h^\nu 2^{-j(\alpha-\nu)}
            \|u\|_{\alpha-\nu}.
        \end{equation}
    Choosing $j_0\geq0$ such that \( 2^{-j_0}\leq h<2^{-j_0+1}\), Combining with \eqref{eq;est;U;j geq0},  we have
\begin{align*}
            |U(t)-U(s)|
            &\leq
            \sum_{j<j_0}|U_j(t)-U_j(s)|
            +
            \sum_{j\geq j_0}|U_j(t)-U_j(s)|\\
            &\lesssim
            h^\nu\|u\|_{\alpha-\nu}
            \sum_{j<j_0}2^{-j(\alpha-\nu)}
            +
            \|u\|_{\alpha-\nu}
            \sum_{j\geq j_0}
            2^{-j\alpha}.
        \end{align*}
        Since $0<\alpha<\nu$, by our choice of $j_0$, we obtain
        \begin{align*}
            |U(t)-U(s)|
            &\lesssim
            \|u\|_{\alpha-\nu}
            \left(
                h^\nu 2^{j_0(\nu-\alpha)}
                +
                2^{-j_0\alpha}
            \right)
            \\
            &\lesssim
            \|u\|_{\alpha-\nu}
            h^{\alpha}.
        \end{align*}
        This proves \eqref{eq:holder-I-nu}. Let $V$ is another solution
        satisfying $\partial_t^\nu V=u$ with \( V(0)=0\), then $W:=U-V$ satisfies
        \[
            \partial_t^\nu W=0,\qquad W(0)=0,
        \]
       then by Lemma \ref{le;R-L integral}, we have $W=I^\nu\p_t^\nu W=0$.
        \par  Finally, suppose that
        $\operatorname{supp}u\subset[-T,T]$. The estimate above already
        controls increments with $|t-s|\leq1$. For $|t-s|>1$, it's easy to check that $\Vert U_{-1}\Vert_{L^\infty((-\infty,1])}\lesssim \Vert u\Vert_{\alpha-\nu}$, for $t\geq1$, \eqref{eq;decom;I;a} for $a=0$ yields that
        \begin{align*}
            \Vert U_{-1}\Vert_{L^\infty}\lesssim \Vert \Delta_{-1}u\Vert_{L^1}+\Vert \Delta_{-1}u\Vert_{L^\infty}
        \end{align*}
           For $\Vert \Delta_{-1}u\Vert_{L^1}$, write $\Delta_{-1}u=k*u$, where $k\in\mathcal S(\mathbb R)$, and choose $\eta\in C_c^\infty(\mathbb R)$ equal to one on a neighborhood of $[-T,T]$. Since $\alpha>0$, the distributional pairing estimate gives
        \begin{align*}
            \int_{\m R}|\Delta_{-1}u(x)|\mathrm dx
            =&
            \int_{\m R}|\langle u(\cdot),\eta(\cdot)\chi(x-\cdot)\rangle|\mathrm dx\\
            \lesssim& 
             \Vert u\Vert_{\alpha-\nu}\int_{\m R}\Vert \eta(\cdot)\chi (x-\cdot)\Vert_{W^{1,1}}\mathrm dx\\
             \lesssim& _T\Vert u\Vert_{\alpha-\nu}.
        \end{align*}
    Hence $\Vert U_{-1}\Vert_{L^\infty}\lesssim_T\Vert u\Vert_{\alpha-\nu} $. Combining with \eqref{eq;est;U;j geq0}, for $|t-s|>1$, we have
        \begin{align*}
            |U(t)-U(s)|\leq 2\Vert U\Vert_{L^\infty}\lesssim |t-s|^{\alpha}\Vert u\Vert_{\alpha-\nu}.
        \end{align*}
        Together with the case of \(|t-s|\le1\), we finish our proof.
    \end{proof}
\end{lemma}

\section{Local well-posedness}\label{sec;local}
In this section, we consider the well-posedness of \eqref{eq;Fractional ODE}. 
\begin{lemma}\label{le;est;b}
    Let $u\in\ml C^\alpha$ for $\alpha>0$, $a\in\m R$. Let $b$ satisfy Assumption \ref{assump}, then we have
    \begin{equation*}
        \Vert b(t,u)\Vert_{L^\infty}\lesssim C_b(1+\Vert u-a\Vert_\alpha).
    \end{equation*}
   Suppose that $v\in\ml C^\alpha$, then we have
    \begin{align*}
        \Vert b(\cdot,u(\cdot))-b(\cdot,v(\cdot))\Vert_{L^\infty}\lesssim C_b\Vert u-v\Vert_\alpha
    \end{align*}
    \begin{proof}
        It's obviously that $u-a\in\ml C^\alpha$. By Assumption \ref{assump}, we have
        \begin{align*}
            \Vert b(t,u)\Vert_{L^\infty}
            \leq&
            \Vert b(t,u)-b(t,a)\Vert_{L^\infty}+C_b\\
            \lesssim&
            C_b(1+\Vert u-a\Vert_{L^\infty})\\
            \lesssim&
            C_b(1+\Vert u-a\Vert_{\alpha})
        \end{align*}
        and 
        \begin{align*}
            \Vert b(\cdot,u(\cdot))-b(\cdot,v(\cdot))\Vert_{L^\infty}\lesssim C_b\Vert u-v\Vert_\alpha.
        \end{align*}
    \end{proof}
\end{lemma}
\begin{lemma}\label{le;est;sigma}
    Let $\alpha\in(0,1)$, $a\in\m R$ and $u\in\ml C^\alpha(\m R)$ Then 
    \begin{equation}\label{eq;est;sigma}
               \Vert\sigma(\cdot,u(\cdot))\Vert_\alpha
        \lesssim C_\sigma(1+\Vert u-a\Vert_\alpha).
    \end{equation}
    Moreover, let $v\in\ml C^\alpha(\m R)$, then
    \begin{equation}
          \Vert \sigma(\cdot,u(\cdot))-\sigma(\cdot,v(\cdot))\Vert_\alpha
          \lesssim C_{\sigma}(1+\Vert u-a\Vert_\alpha+\Vert v-a\Vert_\alpha)\Vert u-v\Vert_\alpha.
    \end{equation}
\end{lemma}

\begin{proof}
By Assumption \ref{assump}, we have
\begin{align*}
    |\sigma(t,u(t))-\sigma(s,u(s))|
    \leq&
    |\sigma (t,u(t))-\sigma(s,u(t))|
    +
    |\sigma (s,u(t))-\sigma(s,u(s))|\\
    \leq&
    C_\sigma |t-s|^\alpha+ C_\sigma |u(t)-u(s)|\\
    \leq&
    C_\sigma|t-s|^\alpha(1+\sup_{s<t}\frac{|u(t)-u(s)|}{|t-s|^\alpha})\\
    \leq &
        C_\sigma|t-s|^\alpha(1+\Vert u-a\Vert_\alpha)
\end{align*}
On the other hand,
\begin{align*}
    \Vert \sigma(\cdot,u(\cdot))\Vert_{L^\infty}
    \lesssim&
    \Vert \sigma(\cdot,u(\cdot))-\sigma(\cdot,a)\Vert_{L^\infty}+C_\sigma\\
    \lesssim&
    C_\sigma\Vert u-a\Vert_{L^\infty}+C_\sigma\lesssim C_\sigma(1+\Vert u-a\Vert_\alpha).
\end{align*}
Combining above estimates, we have
\begin{equation}
    \Vert \sigma(\cdot,u(\cdot))\Vert_\alpha\lesssim C_\sigma(1+\Vert u-a\Vert_\alpha).
\end{equation}

    Set $h=u-v$. By the fundamental theorem of calculus,
    \begin{align*}
        \sigma(t,u(t))-\sigma(t,v(t))
        =\int_0^1 D_x\sigma(t,v(t)+\vartheta h(t))h(t)\,\mathrm d\vartheta.
    \end{align*}
    For $\alpha\in(0,1)$, we have
    \[
        \Big\Vert\int_0^1 f(\cdot,\vartheta)\,\mathrm d\vartheta\Big\Vert_\alpha
        \leq\int_0^1\Vert f(\cdot,\vartheta)\Vert_\alpha\,\mathrm d\vartheta.
    \]
    Hence, by Corollary \ref{coro;est;product;Holder},
    \begin{align*}
        &\Vert \sigma(\cdot,u(\cdot))-\sigma(\cdot,v(\cdot))\Vert_\alpha\\
        &\quad\lesssim
        \int_0^1\Vert h\Vert_\alpha
        \Vert D_x\sigma(\cdot,v(\cdot)+\vartheta h(\cdot))\Vert_\alpha
        \,\mathrm d\vartheta.
    \end{align*}
    As in the proof of \eqref{eq;est;sigma}, Assumption \ref{assump} yields that
    \[
        \Vert D_x\sigma(\cdot,v(\cdot)+\vartheta h(\cdot))\Vert_\alpha
        \lesssim C_{\sigma}
        \bigl(1+\Vert v+\vartheta h-(v+\theta h)(0))\Vert_\alpha\bigr).
    \]
    Since
    \[
        \Vert v+\vartheta h-(v+\theta h)(0))\Vert_\alpha
        \leq(1-\vartheta)\Vert v-a\Vert_\alpha
        +\vartheta\Vert u-a\Vert_\alpha,
    \]
    the claimed regularity follows. Then
    \[
        \Vert \sigma(\cdot,u(\cdot))-\sigma(\cdot,v(\cdot))\Vert_\alpha
        \lesssim C_{\sigma}(1+\Vert u-a\Vert_\alpha+\Vert v-a\Vert_\alpha)\Vert u-v\Vert_\alpha,
    \]
    which completes the proof.
\end{proof}

Let $\phi$ be a smooth function with compact support satisfying
\begin{equation}\label{eq;choice;phi}
  \phi\in[0,1],\quad  \phi=1\; on\; [-1,1],\quad \phi=0\; on \; (-\infty,-2]\cup [2,\infty)
\end{equation}
and let $\phi_M(t)=\phi(t/M)$, we consider the truncated equation.
\begin{equation}
    \p_t^\nu u=\phi_M(t)(b(t,u)+\sigma(t,u)\xi),\quad u(0)=u_0.
\end{equation}
\begin{proposition}\label{prop;global;small b sigma}
    Let $M\geq 1$, $0<\alpha<\nu\leq1$ satisfy $2\alpha-\nu>0$, and let $\xi\in\ml C^{\alpha-\nu}$. Suppose that Assumption \ref{assump} holds. If $C_b$ and $C_\sigma$ are sufficiently small, depending on $\xi$,$\phi$ and $M$, then the equation
    \begin{equation}\label{eq;equation}
        \p_t^\nu u=\phi_M(t)(b(t,u)+\sigma(t,u)\xi),
        \qquad u(0)=u_0,
    \end{equation}
    admits a unique global solution $u\in\ml C^{\alpha}$.
\end{proposition}
\begin{proof}
    By Proposition \ref{le;est;regularity}, \eqref{eq;equation} is equivalent to
    \[
        u=u_0+I^\nu\bigl(\phi_M b(\cdot,u(\cdot))
        +\sigma(\cdot,u(\cdot))\phi_M\xi\bigr).
    \]
    We apply the contraction mapping theorem to the map defined by the right-hand side.

    For $u\in\ml C^\alpha(\m R)$, Lemmas \ref{le;est;b} and \ref{le;est;sigma} with $a=u_0$ give
    \[
        \Vert b(\cdot,u(\cdot))\Vert_{L^\infty}
        \lesssim C_b(1+\Vert u-u_0\Vert_\alpha)
    \]
    and
    \[
        \Vert\sigma(\cdot,u(\cdot))\Vert_\alpha
        \lesssim C_\sigma(1+\Vert u-u_0\Vert_\alpha).
    \]
   Define $C_\phi$ as 
    \begin{equation}\label{eq;C-phi}
        C_\phi=\Vert \phi\Vert_{L^\infty}+\Vert \phi'\Vert_{L^\infty}
    \end{equation}
    Since $M\geq1$, $\alpha-\nu\in(-1,0)$, Corollary \ref{coro;est;product;Holder} yields 
    \[
        \Vert \phi_M\xi\Vert_{\alpha-\nu}\lesssim C_\phi\Vert \xi\Vert_{\alpha-\nu}.
    \]
    and then
    \[
        \Vert\sigma(\cdot,u(\cdot))\phi_M\xi\Vert_{\alpha-\nu}
        \lesssim C_\phi C_\sigma C_\xi(1+\Vert u-u_0\Vert_\alpha),
    \]
    where $C_\xi=\Vert\xi\Vert_{\alpha-\nu}$. Since $\phi_M\xi$ is supported on $[-2M,2M]$, Proposition \ref{le;est;regularity} implies
    \begin{align*}
        &\Big\Vert I^\nu\bigl(\phi_M b(\cdot,u(\cdot))
        +\phi_M\sigma(\cdot,u(\cdot))\xi\bigr)\Big\Vert_{\alpha}\\
        &\qquad\lesssim_M
        C_\phi (C_b+C_\sigma C_\xi)(1+\Vert u-u_0\Vert_{\alpha}).
    \end{align*}
    In particular, every solution satisfies
    \begin{equation}\label{eq;controll;u-u0}
        \Vert u-u_0\Vert_{\alpha}
        \lesssim
        C_\phi(C_b+C_\sigma C_\xi)(1+\Vert u-u_0\Vert_{\alpha}).
    \end{equation}

    Define the closed ball
    \[
        B=\{u\in\ml C^{\alpha}(\m R):\operatorname{supp}(u-u_0)\subset [0,\infty),
        u(0)=u_0,\ \Vert u-u_0\Vert_{\alpha}\leq1\}.
    \]
    For $u$ and $v$ in $B$, Lemma \ref{le;est;b} gives
    \[
        \Vert b(\cdot,u(\cdot))-b(\cdot,v(\cdot))\Vert_{L^\infty}
        \lesssim C_b\Vert u-v\Vert_{\alpha}.
    \]
    Since $u(0)=v(0)=u_0$, Lemma \ref{le;est;sigma} yields
    \begin{align*}
        &\Vert\sigma(\cdot,u(\cdot))
        -\sigma(\cdot,v(\cdot))\Vert_{\alpha}\\
        &\qquad\lesssim
        C_{\sigma}
        (1+\Vert u-u_0\Vert_{\alpha}+\Vert v-u_0\Vert_{\alpha})
        \Vert u-v\Vert_{\alpha}\\
        &\qquad\lesssim
        C_{\sigma}\Vert u-v\Vert_{\alpha}.
    \end{align*}
    Combining these inequalities with the product estimate and Proposition \ref{le;est;regularity}, we obtain
    \begin{equation}\label{eq;contraction}
        \begin{aligned}
            \Vert I^\nu[
            \phi_M(\cdot)( b(\cdot,u(\cdot))-b(\cdot,v(\cdot)))
            &+\big(\sigma(\cdot,u(\cdot))
            -\sigma(\cdot,v(\cdot))\big)\phi_M\xi(\cdot)
            ]\Vert_\alpha\\
            \lesssim_M&
            C_\phi\bigl(C_b+C_{\sigma}C_\xi\bigr)
            \Vert u-v\Vert_\alpha.
        \end{aligned}
    \end{equation}

    Choose the coefficients $C_b$ and $C_\sigma$ sufficiently small dependent on $\phi$, $M$ so that
    \begin{equation}\label{eq;condition;small}
       C_\phi (C_b+C_\sigma C_\xi)\ll1.
    \end{equation}
    Define
    \[
        \Phi(u)=u_0+I^\nu\bigl(\phi_Mb(\cdot,u(\cdot))
        +\sigma(\cdot,u(\cdot))\phi_M\xi\bigr).
    \]
    By the preceding estimate for the integral map, for every $u\in B$,
    \[
        \Vert\Phi(u)-u_0\Vert_\alpha
        \lesssim
        C_\phi(C_b+C_\sigma C_\xi)(1+\Vert u-u_0\Vert_\alpha)
        \leq1.
    \]
    Moreover, $\Phi(u)(0)=u_0$, and hence $\Phi$ maps $B$ into itself. By \eqref{eq;contraction},
    \[
        \Vert\Phi(u)-\Phi(v)\Vert_\alpha
        \lesssim
         C_\phi(C_b+C_{\sigma}C_\xi)\Vert u-v\Vert_\alpha.
    \]
    Thus, under \eqref{eq;condition;small}, $\Phi$ is a contraction on the complete metric space $B$. The contraction mapping theorem therefore yields a unique fixed point $u\in B$.

    To establish uniqueness in the whole space, note that every solution in $\ml C^\alpha(\m R)$ satisfies \eqref{eq;controll;u-u0}. Under the same smallness condition, absorbing the term involving $\Vert u-u_0\Vert_\alpha$ gives
    \begin{equation}\label{eq;bounded;u-u0}
        \Vert u-u_0\Vert_\alpha\leq1.
    \end{equation}
    Hence every such solution belongs to $B$, which proves uniqueness in $\ml C^\alpha$. Finally,
    \[
        \Vert u\Vert_\alpha
        \leq |u_0|+\Vert u-u_0\Vert_\alpha
        \lesssim1+|u_0|.
    \]
\end{proof}
We next remove the smallness assumptions on the coefficients by a scaling argument. Let $\phi$ be a smooth, compactly supported function that equals $1$ on $[-1,1]$, and define
\[
    \Lambda_\lambda u=u(\lambda\cdot),
    \qquad 0<\lambda\leq1.
\]
Set
\[
    \xi^\lambda
    =\lambda^{\nu-\alpha}\Lambda_\lambda\xi,
    \qquad
    b^\lambda(t,x)=\lambda^\nu b(\lambda t,x),
    \qquad
    \sigma^\lambda(t,x)=\lambda^\alpha\sigma(\lambda t,x).
\]
Since $\xi\in\ml C^{\alpha-\nu}$ and $\alpha-\nu<0$,
\[
    \Vert\xi^\lambda\Vert_{\alpha-\nu}
    \lesssim\Vert\xi\Vert_{\alpha-\nu},
\]
uniformly over $0<\lambda\leq1$.

Consider the rescaled truncated equation
\begin{equation}\label{eq;scaling equation}
    \p_t^\nu u^\lambda
    =\phi\bigl(b^\lambda(t,u^\lambda)
    +\sigma^\lambda(t,u^\lambda)\xi^\lambda\bigr),
    \qquad u^\lambda(0)=u_0.
\end{equation}
Under Assumption \ref{assump}, the rescaled coefficients satisfy the same types of estimates, with
\[
    C_{b^\lambda}\lesssim\lambda^\nu C_b,
    \qquad
    C_{\sigma^\lambda}\lesssim\lambda^\alpha C_\sigma.
\]
For example,
\begin{align*}
    |\sigma^\lambda(t,x)-\sigma^\lambda(s,y)|
    &\leq
    \lambda^\alpha C_\sigma
    \bigl(\lambda^\alpha|t-s|^\alpha+|x-y|\bigr)\\
    &\leq
    \lambda^\alpha C_\sigma
    \bigl(|t-s|^\alpha+|x-y|\bigr).
\end{align*}
Consequently, for each fixed $u_0$, choosing $\lambda>0$ sufficiently small dependent on $M$, $\phi$, $b$, $\sigma$ and $\xi$ but independent on $u_0$ and  satisfying
\begin{equation}\label{eq;scaling;small}
       \lambda^\alpha C_\phi(C_b+C_\sigma C_\xi)\ll1.
    \end{equation}
allows us to apply Proposition \ref{prop;global;small b sigma} with $M=1$ and obtain a unique global solution $u^\lambda$ of \eqref{eq;scaling equation} and satisfy
\begin{equation}\label{eq;hypothesis;[0,1]}
    \Vert u^\lambda\Vert_\alpha\lesssim 1+|u_0|
\end{equation}

Define $u(t)=u^\lambda(t/\lambda)$. Using the scaling identity
\[
    \p_t^\nu\Lambda_\lambda u
    =\lambda^\nu\Lambda_\lambda\p_t^\nu u,
\]
we find that
\[
    \p_t^\nu u
    =\phi(t/\lambda)\bigl(b(t,u)+\sigma(t,u)\xi\bigr).
\]
Since $\phi(t/\lambda)=1$ for $t\in[0,\lambda]$, this gives a local solution of the original equation on $[0,\lambda]$.
Hence we have following result
\begin{theorem}
     Let $0<\alpha<\nu\leq1$ satisfy $2\alpha-\nu>0$. Let $\xi\in\ml C^{\alpha-\nu}$ and $|u_0|<\infty$. Suppose that $b$ and $\sigma$ satisfying Assumption \ref{assump}, then the equation
    \begin{equation}
        \p_t^\nu u=b(t,u)+\sigma(t,u)\xi,
        \qquad u(0)=u_0,
    \end{equation}
    admits a unique local solution.
\end{theorem}
\section{Global well-posedness}\label{sec;global}
In this section, we introduce a method for global result. We firstly consider the global solution of approximation equation. Let $\xi^\varepsilon=\rho_\varepsilon\ast\xi$, $\varepsilon>0$, and consider the approximated equation
\begin{equation}\label{eq;Fraction ODE;app}
    \p_t^\nu u^\varepsilon=\phi_M(b(t,u^\varepsilon)+\sigma(t,u^\varepsilon)\xi^\epsilon)
\end{equation}
where $\phi_M(t)=\phi(t/M)$ and $\phi$ is given by \eqref{eq;choice;phi}. Firstly we prove that $u^\varepsilon$ has a unique global solution. 
\begin{proposition}
Let $M\geq1$, $b$ and $\sigma$ satisfy Assumption \ref{assump}, then \eqref{eq;Fraction ODE;app} admits a unique global continuous solution.
\end{proposition}
\begin{proof}
Write the integral equation
\begin{align*}
u^\varepsilon(t)
=&u^\varepsilon(0)
+\frac{1}{\Gamma(\nu)}
\int_0^t(t-s)^{\nu-1}
(\phi_Mb)(s,u^\varepsilon(s))\,\mathrm ds\\
&+\frac{1}{\Gamma(\nu)}
\int_0^t(t-s)^{\nu-1}
(\phi_M\sigma)(s,u^\varepsilon(s))\xi^\varepsilon(s)\,\mathrm ds.
\end{align*}
We first establish an a priori estimate. Under Assumption \ref{assump}, since $M\geq1$, we obtain for 
\begin{align*}
|u^\varepsilon(t)-u^\varepsilon(0)|
\lesssim_M&
C_\phi(C_b+C_\sigma \Vert \xi\Vert_{L^\infty})
\bigl(1+|u^\varepsilon(0)|\bigr)t^\nu\\
&+C_\phi(C_b+C_\sigma  \Vert\xi\Vert_{L^\infty})
\int_0^t(t-s)^{\nu-1}
|u^\varepsilon(s)-u^\varepsilon(0)|\,\mathrm ds.
\end{align*}
Consequently, the fractional Gr\"onwall inequality yields that for any $t\geq0$
\begin{align*}
|u^\varepsilon(t)-u^\varepsilon(0)|
\lesssim{}&
\bigl(1+|u^\varepsilon(0)|\bigr)
\bigl(C_b+C_\sigma C_\xi\bigr)t^\nu\\
&\times
E_\nu\!\left(
C\bigl(C_b
+C_\sigma C_\xi\bigr)t^\nu
\right),
\end{align*}
where $C$ is independent of $t$, and \(E_\nu(z)\) is the Mittag--Leffler function.
\par We now prove existence and uniqueness on an arbitrary
finite interval $[0,T]$. Define the integral map
$\Phi:C([0,T];\mathbb R^d)\to C([0,T];\mathbb R^d)$ by
\begin{align*}
(\Phi u)(t)
={}&u^\varepsilon(0)
+\frac{1}{\Gamma(\nu)}
\int_0^t(t-s)^{\nu-1}\phi_Mb(s,u(s))\,\mathrm ds\\
&+\frac{1}{\Gamma(\nu)}
\int_0^t(t-s)^{\nu-1}
\phi_M\sigma(s,u(s))\xi(s)\,\mathrm ds.
\end{align*}
The assumptions stated above ensure that $\Phi$ is
well defined and takes values in $C([0,T];\mathbb R^d)$.

For $\mu>0$, equip this space with the norm
\[
\|u\|_{\mu,T}
=\sup_{t\in[0,T]}e^{-\mu t}|u(t)|.
\]
This norm is equivalent to the usual supremum norm,
so the space remains complete.

For any $u,v\in C([0,T];\mathbb R^d)$, the Lipschitz
bounds give
\begin{align*}
|(\Phi u)(t)-(\Phi v)(t)|
\leq{}&
\frac{C_\phi C_b}{\Gamma(\nu)}
\int_0^t(t-s)^{\nu-1}|u(s)-v(s)|\,\mathrm ds\\
&+\frac{C_\phi C_\sigma \Vert \xi\Vert_{L^\infty}}{\Gamma(\nu)}
\int_0^t(t-s)^{\nu-1}|u(s)-v(s)|\,\mathrm ds.
\end{align*}
Therefore,
\begin{align*}
&e^{-\mu t}|(\Phi u)(t)-(\Phi v)(t)|\\
&\quad\leq
\frac{C_\phi(C_b+C_\sigma \Vert \xi\Vert_{L^\infty})}
{\Gamma(\nu)}
\|u-v\|_{\mu,T}
\int_0^t(t-s)^{\nu-1}e^{-\mu(t-s)}\,\mathrm ds\\
&\quad\leq
\frac{C_\phi(C_b+C_\sigma \Vert \xi\Vert_{L^\infty})}
{\mu^\nu}
\|u-v\|_{\mu,T},
\end{align*}
where we used
\[
\int_0^\infty r^{\nu-1}e^{-\mu r}\,\mathrm dr
=\Gamma(\nu)\mu^{-\nu}.
\]
Taking the supremum over $t\in[0,T]$, we conclude that
\[
\|\Phi u-\Phi v\|_{\mu,T}
\leq
\frac{C_\phi(C_b+C_\sigma \Vert \xi\Vert_{L^\infty})}
{\mu^\nu}
\|u-v\|_{\mu,T}.
\]
Choose $\mu$ sufficiently large that $\mu\gg \big(C_\phi(C_b+C_\sigma \Vert \xi\Vert_{L^\infty})\big)^{1/\nu}$, then $\Phi$ is a contraction. The Banach fixed-point
theorem gives a unique solution on $[0,T]$. Since $T>0$ is arbitrary, the uniqueness ensures that
solutions on different intervals agree on their overlaps, these solutions define a unique global solution.
\end{proof}
Since $b(t,u^\varepsilon(t))\in L^\infty$, $\sigma(t,u^\varepsilon(t))\xi^\varepsilon\in L^\infty$, we have $u^\varepsilon\in \ml C^\nu\subset \ml C^\alpha$. Next, we derive a uniform estimate for $u^\varepsilon$ in $\ml C^\alpha$. Suppose that $u^{\varepsilon,\lambda}$ satisfy following scaling equation
\begin{equation}
    \p_t^\nu u^{\varepsilon,\lambda}=\phi^\lambda_{M}(t)(b^\lambda(t,u^{\varepsilon,\lambda}(t))+\sigma^\lambda(t,u^{\varepsilon,\lambda}(t))\xi^{\varepsilon,\lambda})
\end{equation}
where $\phi^\lambda_{M}(t)=\phi_M(\lambda t)$. Fix $\lambda$ satisfying \eqref{eq;condition;small} and $M\geq 1$.
\par Fix $\lambda>0$ satisfying \eqref{eq;condition;small} and $M\geq 1$. We firstly obtain the priori estimate. Suppose that, for some integer $k\geq1$,
\begin{equation}\label{eq;hypothesis;induction}
    \|u^{\varepsilon,\lambda}\|_{\mathcal C^\alpha([0,k])}
    \leq C_k(1+|u_0|),
\end{equation}
where $C_k$ is independent of $\varepsilon$. For simplicity, write $u^\lambda=u^{\varepsilon,\lambda}$, $\xi^\lambda=\xi^{\varepsilon,\lambda}$. Set
\[
\begin{aligned}
    h_k(r)
    &:=
  \phi^\lambda_{M}(r)\big( b^\lambda(r,E_{0,k}u^\lambda(r))
    +\sigma^\lambda(r,E_{0,k}u^\lambda(r))\xi^\lambda(r)\big),\\
    g_k(r)
    &:=
   \phi^\lambda_{M}(r)\big(b^\lambda(r,E_{k,k+1}u^\lambda(r))
    +\sigma^\lambda(r,E_{k,k+1}u^\lambda(r))\xi^\lambda(r)\big).
\end{aligned}
\]
where $E_{a,b}$ is the constant extensions in \eqref{eq;constant;extension}. The negative-regularity norms below are understood using fixed localizations around the corresponding intervals.
For $t\in[0,1]$, splitting the integral at $k$ gives
\[
\begin{aligned}
    u^\lambda(k+t)
    &=
    u_0+
    \frac{1}{\Gamma(\nu)}
    \int_0^k(t+k-r)^{\nu-1}h_k(r)\,dr\\
    &\quad+
    \frac{1}{\Gamma(\nu)}
    \int_0^t(t-r)^{\nu-1}g_k(k+r)\,dr\\
    &=u_0+I_{1,k}(t)+I_{2,k}(t).
\end{aligned}
\]
Since $\lambda\leq 1$ and $M\geq1$, we have
\begin{equation*}
    \Vert \phi_{M}^\lambda\Vert_{C_b^1}=\Vert \phi_M^\lambda\Vert_{L^\infty}+\Vert (\phi_M^\lambda)'\Vert_{L^\infty}\leq C_{\phi}
\end{equation*}
 By Lemma~\ref{le;est;regularity} and Corollary \ref{coro;est;product;Holder}, for $0\leq s<t\leq1$,
\[
\begin{aligned}
    |I_{2,k}(t)-I_{2,k}(s)|
    &\lesssim
    |t-s|^\alpha
    C_{\phi}\left(
        C_{b^\lambda}
        +\|\sigma^\lambda(\cdot,E_{k,k+1}u^\lambda)\zeta
          \|_{\mathcal C^{\alpha-\nu}}
    \right)\\
    &\lesssim
    |t-s|^\alpha
    C_{\phi}(C_{b^\lambda}+C_{\sigma^\lambda}C_{\xi^\lambda})
    \left(
        1+\|E_{k,k+1}u^\lambda\|_{\mathcal C^\alpha(\mathbb R)}
    \right)\\
    &\leq |t-s|^\alpha \lambda^\alpha C_{\phi}(C_b+C_\sigma C_\xi)(1+\Vert u^\lambda\Vert_{\ml C^\alpha([k,k+1])})
\end{aligned}
\]
Noting that $I_{2,k}(0)=0$, we have
\begin{equation}\label{eq;est;I2}
    \Vert I_{2,k}\Vert_{\ml C^\alpha([0,1])}\lesssim \lambda^\alpha C_\phi(C_b+C_\sigma C_\xi)(1+\Vert u^\lambda\Vert_{\ml C^\alpha([k,k+1])})
\end{equation}
To estimate the history term $I_{1,k}$, set $G_k(r):=\int_0^r h_k(\tau)\,d\tau$ for \(r\in[0,k]\) and write $\rho=1+\alpha-\nu\in(0,1)$. Lemma \ref{le;est;regularity} gives that
\[
  |G_k(k)|\lesssim k\Vert h_k\Vert_{\alpha-\nu},\quad |G_k(k)-G_k(k-r)|\lesssim k^{1-\rho}r^\rho \Vert h_k\Vert_{\alpha-\nu}.
\]
For $t>0$, integration by parts gives
\[
\begin{aligned}
    \Gamma(\nu)I_{1,k}(t)
    &=(t+k)^{\nu-1}G_k(k)\\
    &\quad+
    (1-\nu)\int_0^k(t+r)^{\nu-2}
    \bigl(G_k(k)-G_k(k-r)\bigr)\,dr.
\end{aligned}
\]
Since $\rho+\nu-1=\alpha>0$, this representation
extends continuously to $t=0$. Moreover,
\[
\begin{aligned}
    |I_{1,k}(0)|
    \lesssim& 
    k^\nu\Vert h_k\Vert_{\alpha-\nu}+k^{1-\rho}\Vert h_k\Vert_{\alpha-\nu}\int_0^kr^{\alpha-1}\mathrm dr\\
    \lesssim&
    k^\nu \Vert h_k\Vert_{\alpha-\nu}
\end{aligned}
\]

For $0<t\leq1$, differentiation gives
\[
\begin{aligned}
    |I_{1,k}'(t)|
    &\lesssim
   k^{1-\rho}\Vert h_k\Vert_{\alpha-\nu}
    \left(
        k^\rho(t+k)^{\nu-2}
        +\int_0^k(t+r)^{\nu-3}r^\rho\,dr
    \right)\\
    &\lesssim
   \Vert h_k\Vert_{\alpha-\nu}t^{\alpha-1}.
\end{aligned}
\]
Consequently, for $0\leq s<t\leq1$,
\[
    |I_{1,k}(t)-I_{1,k}(s)|
    \lesssim
   |t-s|^\alpha \Vert h_k\Vert_{\alpha-\nu}.
\]
By \eqref{eq;hypothesis;induction} and \eqref{eq;scaling;small}, we have
\begin{align*}
    \Vert h_k\Vert_{\alpha-\nu}
    \lesssim&
    C_\phi(C_{b^\lambda}+C_{\sigma^\lambda}C_{\xi^\lambda})
    \left(
        1+\|E_{0,k}u^\lambda\|_{\mathcal C^\alpha(\mathbb R)}
    \right)\\
    \lesssim&\lambda^\alpha C_\phi(C_{b}+C_{\sigma}C_{\xi})(1+\Vert u^\lambda\Vert_{\ml C^{\alpha}([0,k])})\\
    \lesssim&C_{k}(1+|u_0|)
\end{align*}
Combining this estimate with the bound for $I_{1,k}(0)$,
we obtain
\[
    \|I_{1,k}\|_{\mathcal C^\alpha([0,1])}
    \lesssim (1+k^\nu)C_k (1+|u_0|)
\]
Hence we have
\begin{align*}
    \Vert u^\lambda\Vert_{\ml C^{\alpha}([k,k+1])}
    \lesssim& 
    |u_0|
    +
    \|I_{1,k}\|_{\mathcal C^\alpha([0,1])}+ \|I_{2,k}\|_{\mathcal C^\alpha([0,1])}\\
    \lesssim& 
   (1+k^\nu)C_k (1+|u_0|)
    +
    \lambda^\alpha C_\phi(C_b+C_\sigma C_\xi)(1+\Vert u^\lambda\Vert_{\ml C^\alpha([k,k+1])})
\end{align*}
 by the choice of $\lambda$ in \eqref{eq;scaling;small}, we can absorb the term on the right hand side, hence we prove that 
 \begin{align*}
      \Vert u^\lambda\Vert_{\ml C^{\alpha}([k,k+1])}\lesssim C_{k+1} (1+k^\nu)C_k.
 \end{align*}
 By choosing a suitable $C_{k+1}$, we have
 \begin{equation}
     \|u^\lambda\|_{\mathcal C^\alpha([0,k+1])}
    \leq C_{k+1}(1+|u_0|),
 \end{equation}
 By \eqref{eq;hypothesis;[0,1]} and induction, \eqref{eq;hypothesis;induction} hold for any $k\geq0$.
 Scaling back, we have
 \begin{equation}
     \Vert u^{\epsilon}\Vert_{\ml C^\alpha[0,k\lambda]}\lesssim 1+|u_0|
 \end{equation}
 uniform for $\varepsilon>0$. Since the map $(\xi,u_0)\mapsto u$ is local Lipschitz from $\ml C^{\alpha-\nu}\times\m R^d\to \ml C^\alpha$, we have $u$ is the global solution of \eqref{eq;equation}, since $M$ is arbitrary, hence \eqref{eq;Fractional ODE} admits a global solution, then we finish the proof of Theorem \ref{th;main result}.
\bibliography{ref}
\bibliographystyle{alpha}
\end{document}